\documentclass[a4paper,12pt]{article}
\usepackage{color}
\usepackage{amsmath,amssymb,amsthm,graphics,latexsym,amsfonts}
\usepackage{lmodern,amssymb,booktabs,tikz}
\usepackage{fancyhdr}
\usepackage{color}
\usepackage{graphics}
\usepackage{epsfig}
\usepackage{epstopdf}

\title{\Large Sharp bounds for the harmonic and Randi\'c indices of line graphs and claw-free graphs
\thanks{The work was supported by the Youth Fund Project of Lanzhou Jiaotong University (No. 1200061328), 2026 Graduate Education and Teaching Quality Improvement Project of Lanzhou Jiaotong University(No. JG202634), NSFC (No. 12661072, No. 12601667),and Shangdong Provincial Natural Science Foundation(ZR2026QC0009)}}
\author{Tao Wang$^a$, {Baoyindureng Wu$^b$ \footnote{Corresponding author.
Email: baoywu@163.com (B. Wu)},Zhenzhen Li$^c$}\\
\small $^a$ Institute of Applied Mathematics, Lanzhou Jiaotong
University \\ \small  Lanzhou, Gansu 730070, P.R.China \\
\small $^b$ College of Mathematics and System Sciences, Xinjiang
University \\ \small  Urumqi, Xinjiang 830046, P.R.China \\
\small  $^c$ School of Mathematics and Statistics, Heze
University \\ \small  Heze, Shandong 274015, P.R.China \\}
\date{}

\newtheorem{theorem}{Theorem}[section]
\newtheorem{lemma}[theorem]{Lemma}

\newtheorem{proposition}[theorem]{Proposition}

\usepackage{indentfirst}

\begin{document}
\maketitle {\small \noindent{\bfseries Abstract}
Let $G$ be a connected simple graph with $n\ge3$ vertices and $m$ edges. The best linear lower bounds for the Randi\'c index of $L(G)$ in terms of $n$ and $m$ have coefficients $1/4$ and $2/9$, respectively. For the first bound we prove $H(L(G))\ge(n-s)/2$, where $H$ is the harmonic index and $s$ counts the vertices adjacent to leaves. Equality holds exactly for stars and cycles, and $H(L(G))>n/4$. For the second bound we prove $R(G)>2|V(G)|/9$ for every nontrivial connected claw-free graph $G$. A family of simple bipartite graphs has line graphs approaching this constant. We also give a five-vertex tree and two explicit claw-free graphs that disprove proposed stronger bounds.


\section {\large Introduction}
All graphs are finite and simple. For a graph $G$, let $d_G(v)$ denote the degree of $v$ and $N_G(v)$ its open neighbourhood. The  Randi\'c and harmonic indices are
\[
 R(G)=\sum_{uv\in E(G)}\frac{1}{\sqrt{d_G(u)d_G(v)}},\qquad
 H(G)=\sum_{uv\in E(G)}\frac{2}{d_G(u)+d_G(v)}.
\]
The Randi\'c index \cite{Randic} is one of the most studied degree-based graph invariants; see the survey \cite{Li}. The harmonic index first appeared
in connection with conjectures of the computer program Graffiti \cite{Fajtlowicz}; see the survey \cite{Ali}. Later on, various generalizations and modifications were introduced, such as the general Randi\'c indices index \cite{Liang} and the general sum-connectivity index \cite{Chen}.

The arithmetic--geometric mean inequality gives $H(G)\leq R(G)$. For a connected graph of order $n\ge2$, Bollob\'as and Erd\H{o}s~\cite{Bollobas} proved $R(G)\geq\sqrt{n-1}$, and Zhong~\cite{Zhong} proved $H(G)\ge 2(n-1)/n$. The star attains both bounds. Thus each index divided by $n$ can tend to zero on connected graphs. At the other extreme, the arithmetic--geometric mean inequality gives $H(X)\leq R(X)$ edge by edge, and a regular graph of positive degree has $H(G)=R(G)=n/2$. For a survey of extremal results on the harmonic index and its variants, see Ali, Zhong and Gutman~\cite{Ali}.
The line graph $L(G)$ has vertex set $E(G)$, with adjacency given by a shared endpoint. A graph is claw-free if it contains no induced copy of $K_{1,3}$. Every line graph is claw-free because the neighbours of an edge are covered by the two cliques at its endpoints. Carballosa et al.~\cite{Carballosa} used the maximum degree of $G$ to bound $H(L(G))$ in terms of $H(G)$. Here the question is how small an index of $L(G)$ can be as a function of the order of $G$ or of $L(G)$.

Zhang and Wu~\cite{Zhang} proved $R(L(T))>|V(T)|/4$ for trees of order at least three. Wang, Wu and Wang~\cite{Wang} proved the harmonic analogue for trees, settling Conjecture~6 of~\cite{Zhang}, and extended it to unicyclic graphs. They proposed the same strict bound for all connected graphs of order at least three. Zou and Zhong~\cite{Zou} subsequently obtained a bound for trees using the modified Randi\'c index, whose edge weight $1/\max\{d_G(u),d_G(v)\}$ is at most the harmonic weight. Their result implies both tree bounds. When $G$ has minimum degree at least two, Ili\'c~\cite[Theorem~1.4]{Ilic} proved the stronger bound $H(L(G))\ge n/2$.
We prove their Conjecture~1.1 by counting the vertices adjacent to leaves. Such a vertex is called a \emph{support vertex}.

\begin{theorem}\label{thm:harmonic}
Let $G$ be a connected graph of order $n\ge3$ with $s$ support vertices. Then
\begin{equation}\label{eq:main}
 H(L(G))\ge\frac{n-s}{2},
\end{equation}
with equality if and only if $G\cong K_{1,n-1}$ or $G\cong C_n$. Moreover, $H(L(G))>n/4$, and the infimum of $H(L(G))/n$ over these graphs is $1/4$.
\end{theorem}

A second question arises when the index is divided by the order of the line graph itself, $|V(L(G))|=|E(G)|$. Ili\'c~\cite[Theorem~1.5]{Ilic} disproved the bound $R(G)>|V(G)|/4$ and the stronger bound proposed in Conjectures~4 and~3 of~\cite{Zhang} by constructing line graphs of multigraphs. His examples give an upper bound of $\sqrt3-3/2$ for the infimum of $R(G)/|V(G)|$. Problem~3.5 of~\cite{Ilic} asks for the exact infimum and whether the coefficient $1/4$ holds for line graphs of connected simple graphs.
\begin{theorem}\label{th:results}
Every connected claw-free graph $X$ of order $n\ge2$ satisfies $R(X)>2n/9$. Moreover,
\begin{equation}\label{eq:inf}
 \inf_X\frac{R(X)}{|V(X)|}
 =\inf_G\frac{R(L(G))}{|E(G)|}=\frac2 9,
\end{equation}
where $X$ ranges over these claw-free graphs and $G$ over connected simple bipartite graphs with at least two edges.
\end{theorem}
The restriction $n\ge2$ follows the claw-free conjecture of~\cite{Zhang}. Allowing $K_1$ would make the first infimum zero. Theorems~\ref{thm:harmonic} and~\ref{th:results} together give, for every connected simple graph $G$ with $n\ge3$ vertices and $m$ edges,
\begin{equation}\label{eq:joint}
 R(L(G))>\max\!\left\{\frac n4,\frac{2m}{9}\right\}.
\end{equation}
We give a tree sequence witnessing sharpness of the first coefficient in Section~\ref{sec:order} and simple bipartite graphs witnessing sharpness of the second in Section~\ref{sec:sharp}.

\section{Bounds in terms of the order of the original graph}\label{sec:order}
For connected graphs $G$ of minimum degree at least two, Ili\'c~\cite[Theorem~1.4]{Ilic} proved $R(L(G))\ge H(L(G))\ge n/2\ge R(G)$, with $R(L(G))=R(G)$ precisely for cycles. This settles Conjecture~5 of~\cite{Zhang}. His proof sums a reciprocal inequality over cliques in $L(G)$. To allow leaves, we change the local parameter at support vertices.

\begin{proof}[\bf Proof of Theorem~\ref{thm:harmonic}]
Let $\mathcal S$ be the set of support vertices, write $d(v)=d_G(v)$, and put $m=|E(G)|$. For each edge $e=uv$, its degree in $L(G)$ is $d_{L(G)}(e)=d(u)+d(v)-2$. For each vertex $v$, let $\Gamma(v)$ consist of the edges incident with $v$, and set
\[
 \lambda_v=
 \begin{cases}
 d(v)-1,& v\in\mathcal S,\\
 d(v), & v\notin\mathcal S.
 \end{cases}
\]
Every support vertex has degree at least two, since $G$ is connected and $n\geq3$. Hence $\lambda_v>0$. For every $e=vu\in \Gamma(v)$ we have $d_{L(G)}(e)\geq\lambda_v$, since $d(u)\geq 2$ whenever $v\notin\mathcal S$.

By~\cite[Lemma~2.1]{Ilic}, any $x,y\ge\lambda>0$ satisfy
\begin{equation}\label{eq:local}
 \frac{2}{x+y}\ge\frac{1}{\max\{x,y\}}
 \ge\frac1x+\frac1y-\frac1\lambda .
\end{equation}
Indeed, if $x\ge y$, the two inequalities follow from $x+y\le2x$ and $1/y\le1/\lambda$. Equality throughout holds precisely when $x=y=\lambda$.

Because $G$ is simple, each edge of $L(G)$ comes from a pair of edges in exactly one $\Gamma(v)$. Apply~\eqref{eq:local} with $\lambda=\lambda_v$ to each such pair. Each edge in $\Gamma(v)$ occurs in $d(v)-1$ pairs, so
\begin{equation}\label{eq:count}
 H(L(G))\ge
 \sum_{v\in V(G)}(d(v)-1)\sum_{e\in \Gamma(v)}\frac1{d_{L(G)}(e)}
 -\sum_{v\in V(G)}\frac{\binom{d(v)}{2}}{\lambda_v}.
\end{equation}
In the first sum each edge $uv$ contributes $((d(u)-1)+(d(v)-1))/d_{L(G)}(vu)=1$, so this sum equals $m$. A vertex outside $\mathcal S$ contributes $(d(v)-1)/2$ to the second sum, and a vertex in $\mathcal S$ contributes $d(v)/2$. The second sum is therefore $(2m-n+s)/2$. Substitution into~\eqref{eq:count} gives~\eqref{eq:main}.

Suppose $G$ has a leaf and is not a star. Choose $v\in\mathcal S$ and a leaf $u$ adjacent to $v$. By connectedness, $v$ also has a nonleaf neighbour $w$, for otherwise $v$ and its leaf neighbours would form the whole graph. Then $d_{L(G)}(vu)=d(v)-1<q_{vw}$, and the first inequality in~\eqref{eq:local} is strict for this pair.

If $G$ has no leaves, every vertex has degree at least two. Equality in~\eqref{eq:main} forces equality throughout~\eqref{eq:local} for every pair in every $\Gamma(v)$. Each edge $vu$ belongs to such a pair at $v$, and hence $d_{L(G)}(vu)=\lambda_v=d(v)$. It follows that $d(u)=2$ for every vertex $u$, so $G$ is a cycle. Finally, $L(K_{1,n-1})\cong K_{n-1}$ has harmonic index $(n-1)/2$, and $L(C_n)\cong C_n$ has harmonic index $n/2$. Both attain~\eqref{eq:main}.

Choose one leaf adjacent to each support vertex. These leaves are distinct and lie outside $\mathcal S$, so $2s\le n$. Equality in $H(L(G))\ge n/4$ would require both equality in~\eqref{eq:main} and $2s=n$. A star has $s=1$ and a cycle has $s=0$, so neither satisfies this condition when $n\ge3$.

For sharpness, let $S(G)$ denote the graph obtained by subdividing every edge of $G$ once and put $U_{2r+1}=S(K_{1,r})$. For $r\ge2$, its line graph is a clique of order $r$ with one leaf attached to each vertex. A clique edge has weight $1/r$ in both indices. A pendant edge has harmonic weight $2/(r+1)$ and Randi\'c weight $1/\sqrt r$. Thus
\begin{equation}\label{eq:stars}
 H(L(U_{2r+1}))=\frac{r-1}{2}+\frac{2r}{r+1},
 \qquad R(L(U_{2r+1}))=\frac{r-1}{2}+\sqrt r .
\end{equation}
Dividing by $2r+1$ and letting $r\to\infty$ gives $1/4$ in both cases. The first limit is the sharpness example in~\cite{Wang}. The second shows sharpness of the coefficient of $n$ in~\eqref{eq:joint}.
\end{proof}

\subsection{A five-vertex obstruction to the proposed exact minimum}
The trees in~\eqref{eq:stars} also appear in two proposed exact bounds. Obtain $U_{2r}$ by deleting a leaf from $S(K_{1,r})$, and put $f(n)=R(L(U_n))$. Zhang and Wu~\cite[Conjectures~1 and~2]{Zhang} proposed $R(L(G))\ge f(n)$ for $n\ge3$, first for trees and then for connected graphs, with equality precisely when $G\cong U_n$.

\begin{proposition}\label{prop:randic}
Let $T$ be the tree obtained by subdividing exactly one edge of $K_{1,3}$ once. Then $R(L(T))<f(5)$.
\end{proposition}

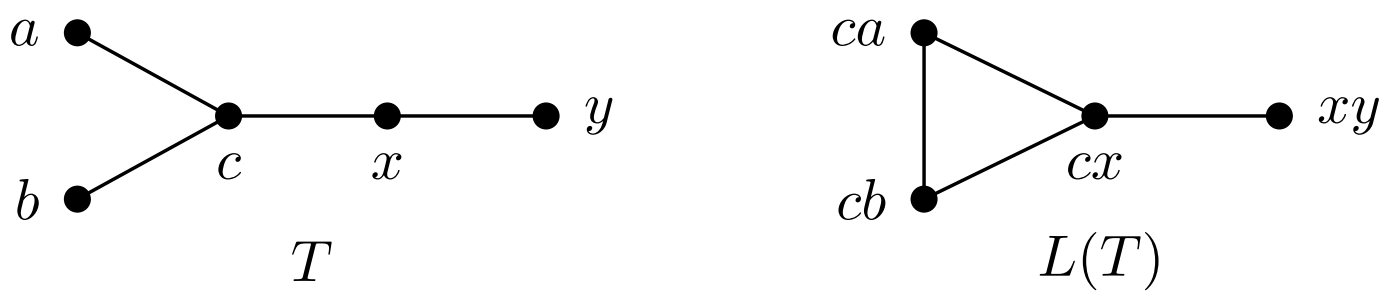
\begin{figure}[htbp]
\centering
\begin{tikzpicture}[x=1cm,y=1cm,line width=.65pt,
  v/.style={circle,fill=black,inner sep=1.8pt},every node/.style={font=\small}]
\begin{scope}
 \coordinate (a) at (0,.55); \coordinate (b) at (0,-.55);
 \coordinate (c) at (1,0); \coordinate (x) at (2.05,0);
 \coordinate (y) at (3.1,0);
 \draw (a)--(c)--(b) (c)--(x)--(y);
 \foreach \i/\p in {a/left,b/left,c/below,x/below,y/right}
   {\node[v,label=\p:$\i$] at (\i) {};}
 \node at (1.55,-.96) {$T$};
\end{scope}
\begin{scope}[xshift=5.6cm]
 \coordinate (p) at (0,.55); \coordinate (q) at (0,-.55);
 \coordinate (r) at (1.13,0); \coordinate (s) at (2.35,0);
 \draw (p)--(q)--(r)--cycle (r)--(s);
 \node[v,label=left:$ca$] at (p) {};
 \node[v,label=left:$cb$] at (q) {};
 \node[v,label=below:$cx$] at (r) {};
 \node[v,label=right:$xy$] at (s) {};
 \node at (1.17,-.96) {$L(T)$};
\end{scope}
\end{tikzpicture}
\caption{The five-vertex tree $T$ and its edge-labelled line graph.}
\label{fig:tree}
\end{figure}

\begin{proof}
The vertices $ca,cb,cx,xy$ of $L(T)$ have degrees $2,2,3,1$, respectively (Fig~\ref{fig:tree}). Since $U_5=P_5$ and $L(P_5)\cong P_4$, we obtain
\[
 R(L(T))=\frac12+\frac{2}{\sqrt6}+\frac1{\sqrt3}
 =\frac12+\frac{1+\sqrt2}{\sqrt3}
 <\frac12+\sqrt2=R(P_4)=f(5).
\]
Here $(1+\sqrt2)^2=3+2\sqrt2<6$.
\end{proof}

\section{A lower bound for every claw-free graph}\label{sec:lower}
To prove the first assertion of Theorem~\ref{th:results}, write $d_u=d_X(u)$ and $N(u)=N_X(u)$. For adjacent vertices $u,v$, define a weight on the ordered pair $(u,v)$ by
\[
 c(u,v)=(1-d_u/d_v)_+, \qquad x_+=\max\{x,0\}.
\]

\begin{lemma}\label{lem:cap}
If $I$ is an independent set in a claw-free graph with no isolated vertices, then for each vertex $v$,
\begin{equation}\label{eq:cap}
 \mathbf 1_{\{v\in I\}}+\sum_{u\in I\cap N(v)} c(u,v)\le1 .
\end{equation}
\end{lemma}

\begin{proof}
If $v\in I$, the sum is empty. Otherwise, $I\cap N(v)$ contains at most two vertices. If it contains two vertices $u,w$, each other neighbour of $v$ must be adjacent to $u$ or $w$, since otherwise those three vertices and $v$ induce a claw. Hence $d_v-2\le(d_u-1)+(d_w-1)$. If both weights are positive, their sum is $2-(d_u+d_w)/d_v\le1$. If at most one weight is positive, the result follows from $0\le c(u,v)\le1$.
\end{proof}

\begin{proof}[\bf Proof of the Theorem~\ref{th:results}]
Put $x_u=d_u^{-1/2}$ and $r_u=x_u\sum_{v\in N(u)}x_v$. In particular, $\sum_u r_u=2R(X)$. Give each vertex $u$ an independent exponential clock with rate $x_u$. Select $u$ if its clock rings before those of all its neighbours. The selected vertices form an independent set $I$, and the exponential minimum rule gives
\[
 p_u=\Pr(u\in I)=\frac{x_u}{x_u+\sum_{v\in N(u)}x_v}=\frac1{1+d_u r_u}.
\]
Taking expectations in~\eqref{eq:cap}, summing over $v$, and interchanging the sums gives
\begin{equation}\label{eq:sum}
 N\ge\sum_{u\in V(X)}p_u\left(1+\sum_{v\in N(u)}c(u,v)\right).
\end{equation}
We claim that the summand at $u$ is strictly greater than $2-9r_u/4$.

Write $d=d_u$ and $r=r_u$. If $d\ge2$, the inequality $(1-z)_+\ge1-\sqrt z$ for $z>0$ gives $\sum_{v\in N(u)}c(u,v)\ge d(1-r)$. After multiplication by $1+dr$, the required comparison follows from
\begin{align*}
 1+d(1-r)-\left(2-\tfrac94r\right)(1+dr)
 &=d\left(1-\tfrac32r\right)^2+\tfrac94r-1\\
 &\ge 2\left(1-\tfrac32r\right)^2+\tfrac94r-1
 =\tfrac92\left(r-\tfrac5{12}\right)^2+\tfrac7{32}>0.
\end{align*}
If $u$ is a leaf with neighbour $v$, then $r=1/\sqrt{d_v}$, $c(u,v)=1-r^2$, and
\[
 2-r^2-\left(2-\tfrac94r\right)(1+r)=\frac{r(1+5r)}4>0.
\]
This proves the claim also for $d=1$. Inserting it in~\eqref{eq:sum} yields
\[
 N>2N-\frac94\sum_u r_u=2N-\frac92 R(X),
\]
which rearranges to $R(X)>2N/9$.
\end{proof}

\section{Two counterexamples}\label{sec:examples}
Wang, Wu and Wang~\cite[Conjecture~1.2]{Wang} proposed $H(X)>|V(X)|/4$ for all connected claw-free graphs $X$ of order at least two. Ili\'c's counterexamples to the analogous Randi\'c inequality also disprove the harmonic inequality, since $H(X)\le R(X)$~\cite[Remark~3.4(b)]{Ilic}. We calculate both indices for a construction with two choices of an initial graph. The first recovers Ili\'c's family and gives an explicit harmonic counterexample. The second gives a line graph of a simple bipartite graph, as required by the second question in Problem~3.5 of~\cite{Ilic}.

Let $p,k$ be positive integers, and let $Y$ be a connected $r$-regular graph of order $t=pk$ whose vertices are partitioned into $p$ cliques $C_i$ of order $k$. For each $i$, add a clique $B_i$ on $3k$ new vertices and join every vertex of $C_i$ to every vertex of $B_i$. Finally attach a distinct new leaf to each vertex of each $B_i$. Denote the resulting graph by $X$. It has $7t$ vertices. The vertices of $Y$ now have degree $a=r+3k$, the vertices in the cliques $B_i$ have degree $b=4k$, and the remaining $3t$ vertices are leaves.

\begin{table}[htbp]
\centering
\caption{The four edge types in $X$ and their weights in the two indices.}\label{tab:edges}
\renewcommand{\arraystretch}{1.23}
\begin{tabular}{@{}lccc@{}}\toprule
Edge type & Number of edges & Harmonic weight & Randi\'c weight\\\midrule
Within $Y$ & $tr/2$ & $1/a$ & $1/a$\\
Within the cliques $B_i$ & $p\binom{3k}{2}$ & $1/b$ & $1/b$\\
Between $C_i$ and $B_i$ & $3tk$ & $2/(a+b)$ & $1/\sqrt{ab}$\\
Pendant & $3t$ & $2/(b+1)$ & $1/\sqrt b$\\\bottomrule
\end{tabular}
\end{table}

Summing the contributions in Table~\ref{tab:edges} gives
\begin{align}
 \frac{H(X)}{t}
 &=\frac{r}{2a}+\frac{3(3k-1)}{8k}+\frac{6k}{a+b}+\frac6{b+1},\label{eq:familyH}\\
 \frac{R(X)}{t}
 &=\frac{r}{2a}+\frac{3(3k-1)}{8k}+\frac{3k}{\sqrt{ab}}+\frac3{\sqrt b}.\label{eq:familyR}
\end{align}

\begin{proposition}\label{prop:hclaw}
For each integer $k\ge60$, there is a connected claw-free graph $X_k$ of order $7k^2$ with $H(X_k)<7k^2/4$.
\end{proposition}
\begin{proof}
Take $p=k$ and $Y=K_t$ with $t=k^2$. This is the case of equal parameters in Ili\'c's construction~\cite[Construction~3.1]{Ilic}. For $v\in C_i$, the cliques $V(Y)\setminus\{v\}$ and $B_i$ cover $N_X(v)$. For $v\in B_i$, all neighbours except its leaf form the clique $(B_i\setminus\{v\})\cup C_i$. Thus $X$ is connected and claw-free. Here $r=t-1$ and $a=t+3k-1>k^2$. The four terms in~\eqref{eq:familyH} are strictly smaller than $1/2$, $9/8$, $6/k$ and $3/(2k)$, respectively. Consequently
\[
 \frac{H(X)}t<\frac{13}{8}+\frac{15}{2k}\le\frac74.
\]
For $k=60$ this gives $H(X)<6300$ on $25{,}200$ vertices.
\end{proof}

\begin{proposition}\label{prop:finite}
There is a connected simple bipartite graph $G$ such that
\[
 \frac{R(L(G))}{|E(G)|}=\frac{2683}{10752}<\frac14.
\]
\end{proposition}
\begin{proof}
Fix $k\ge4$, put $p=k^2-4k+2$, and take the complete bipartite graph $K_{k,p}$ with parts of sizes $k$ and $p$. At every vertex in the part of size $p$ attach $3k$ paths of length two, using distinct new vertices throughout. The resulting graph $G$ is simple, connected and bipartite.

To identify $L(G)$ with $X$, take $Y=L(K_{k,p})$. Its $t=kp$ vertices have degree $r=k+p-2$. For each vertex in the part of size $p$, its $k$ original incident edges form one $C_i$ in $Y$. The first edges of the $3k$ attached paths form $B_i$ and are adjacent to all of $C_i$ in $L(G)$. The last edge of each path gives a distinct leaf. Thus $X\cong L(G)$, $|E(G)|=7t$ and $a=r+3k=k^2$. Substitution into~\eqref{eq:familyR} gives
\[
 \frac{R(L(G))}{t}=\frac{13}{8}+\frac3{\sqrt k}-\frac{15}{8k}.
\]
Taking $k=576=24^2$ and dividing by $7$ yields $1/4-15/(56k)=2683/10752$.
\end{proof}

\section{Sharpness within line graphs of simple bipartite graphs}\label{sec:sharp}
Proposition~\ref{prop:finite} puts the ratio below $1/4$. To approach the lower bound $2/9$, we use successive bipartite layers in which the number of edges doubles up to the final layer of leaves. Fix integers $h\ge1$ and $k\ge2$. Use layers $V_0,\ldots,V_{h+2}$. Start with $|V_0|=k^h$. For $0\le i\le h$, partition $V_i$ into groups of size $k^{h-i}$. For each group, add $2k^{h+1-i}$ new vertices in $V_{i+1}$ and join each of them to every vertex of that group. Finally give each vertex in $V_{h+1}$ its own leaf in $V_{h+2}$. Denote the resulting graph by $G_{h,k}$. Each step multiplies the layer size by $2k$ until $V_{h+1}$, so the required divisibilities hold. The first step gives a complete bipartite graph, and each later vertex has a neighbour in the preceding layer. Thus $G_{h,k}$ is connected, simple and bipartite.

For a vertex of $V_i$, denote its numbers of neighbours in the preceding and following layers by $a_i$ and $b_i$, respectively. The construction gives
\[
\begin{array}{c|cc}
 i & a_i & b_i\\ \hline
 0 & 0 & 2k^{h+1}\\
 1\le i\le h & k^{h+1-i} & 2k^{h+1-i}\\
 h+1 & 1 & 1\\
 h+2 & 1 & 0 .
\end{array}
\]
Write $d_i=a_i+b_i$. Let $E_i$ be the set of edges from $V_i$ to $V_{i+1}$ and put $M_i=|E_i|$. Since $b_i=2a_i$ for $1\le i\le h$, counting incidences at $V_i$ gives
\begin{equation}\label{eq:sizes}
 M_i=2^iM_0\ (0\le i\le h),\qquad M_{h+1}=M_h,\qquad
 |E(G_{h,k})|=(3\cdot2^h-1)M_0 .
\end{equation}

\begin{proposition}\label{prop:limits}
For every fixed $h\ge1$,
\[
 \lim_{k\to\infty}\frac{R(L(G_{h,k}))}{|E(G_{h,k})|}
 =\frac{4\cdot2^h-1}{6(3\cdot2^h-1)} .
\]
\end{proposition}
\begin{proof}
An edge in $E_i$ has line-graph degree $q_i=d_i+d_{i+1}-2$. Adjacent edges belong either to the same $E_i$ or to two consecutive classes. The contribution from pairs within $E_i$, divided by $M_i$, is
\[
 \frac{(b_i-1)+(a_{i+1}-1)}{2q_i}.
\]
For fixed $h$ and $k\to\infty$, this tends to $1/2$ for $i=0$, since $d_1/d_0\to0$ and $b_0=d_0$. It tends to $1/3$ for $1\le i\le h$, since $b_i/d_i=2/3$ and $d_{i+1}/d_i\to0$. It vanishes for $i=h+1$ because $b_{h+1}=a_{h+2}=1$.

For $1\le i\le h+1$, the contribution from pairs in $E_{i-1}$ and $E_i$, divided by $M_i$, is $a_i/\sqrt{q_{i-1}q_i}$. For $1\le i\le h$ we have $q_i\ge a_i$ and $q_{i-1}\ge k a_i$, since $d_i\ge2$ and $d_{i-1}\ge k a_i$. The contribution per edge is therefore at most $k^{-1/2}$. At $i=h+1$ it is $1/\sqrt{3k}$, since $q_h=3k$ and $q_{h+1}=1$. All cross-class contributions thus vanish after division by $M_0$ and passage to the limit with $h$ fixed.

By~\eqref{eq:sizes}, the limit of $R(L(G_{h,k}))/M_0$ is
\[
 \frac12+\frac13\sum_{i=1}^h2^i=\frac{4\cdot2^h-1}{6}.
\]
Dividing by $3\cdot2^h-1$ proves the assertion.
\end{proof}

For each $h$, Proposition~\ref{prop:limits} bounds the infimum over simple bipartite roots from above. Letting $h\to\infty$ gives $2/9$. The lower bound in Section~\ref{sec:lower} applies to the entire claw-free class, which contains all the line graphs in this construction. This proves~\eqref{eq:inf} and the sharpness of the coefficient of $m$ in~\eqref{eq:joint}. Neither infimum in~\eqref{eq:inf} is attained.

%

\end{document}